\documentclass[paper=a4,
               headinclude=false,
               headsepline,
               footinclude=false,
               footsepline,
               plainfootsepline,
               abstract=true,
               twoside,
               fontsize=11pt]{scrartcl}
\usepackage{srcltx}
\usepackage{scrlayer-scrpage}
\usepackage{amsmath,amsfonts,amsthm,amssymb}
\usepackage[svgnames,x11names,rgb]{xcolor}
\usepackage{graphicx}
\usepackage{libertinus}
\usepackage{bm}
\usepackage{tkz-euclide}
\usepackage{tikz}
\usetikzlibrary{shapes}
\usetikzlibrary{calc}
    \def\r{0.809}
    \def\s{0.52}%
    \def\m{0.3}%

    \def\hfSmall{0.15}
    \def\bsSmall{12pt}
    \def\hsSmall{1.8pt}
    \def\lWSmall{0.7pt}

    \def\hf{0.22}
    \def\bs{18pt}
    \def\hs{3.8pt}
    \def\lW{1.7pt}
    \def\hoLesSmall{%
      \node[draw=black,fill=lightgray,minimum size=\bsSmall] (OO) at (0,0)  {}; %
      \node[draw=black,fill=white,minimum size=\hsSmall] (O) at (0,0*\hfSmall) {} ;%
      \node[draw=black,fill=white,minimum size=\hsSmall] (A) at (0,1*\hfSmall) {} ;%
      \node[draw=black,fill=white,minimum size=\hsSmall] (B) at ( .951*\hfSmall , .309*\hfSmall) {} ;%
      \node[draw=black,fill=white,minimum size=\hsSmall] (C) at ( .58778*\hfSmall,-.809*\hfSmall) {} ;%
      \node[draw=black,fill=white,minimum size=\hsSmall] (D) at (-.58778*\hfSmall,-.809*\hfSmall) {} ;%
      \node[draw=black,fill=white,minimum size=\hsSmall] (E) at (-.951*\hfSmall , .309*\hfSmall) {} ;%
    } %
    \def\hoLes{%
      \node[draw=black,fill=lightgray,minimum size=\bs] (OO) at (0,0)  {}; %
      \node[draw=black,fill=white,minimum size=\hs] (O) at (0,0*\hf) {} ;%
      \node[draw=black,fill=white,minimum size=\hs] (A) at (0,1*\hf) {} ;%
      \node[draw=black,fill=white,minimum size=\hs] (B) at ( .951*\hf , .309*\hf) {} ;%
      \node[draw=black,fill=white,minimum size=\hs] (C) at ( .58778*\hf,-.809*\hf) {} ;%
      \node[draw=black,fill=white,minimum size=\hs] (D) at (-.58778*\hf,-.809*\hf) {} ;%
      \node[draw=black,fill=white,minimum size=\hs] (E) at (-.951*\hf , .309*\hf) {} ;%
    } %
  \tikzset{%
    OA/.pic={%
      \hoLes%
    \draw[draw=darkgray, line width=\lW,cap=round,shorten >=-1.3pt ,shorten <=-1.3pt] (O)--(A);}%
  }
  \tikzset{%
    BE/.pic={%
      \hoLes%
    \draw[draw=darkgray, line width=\lW,cap=round,shorten >=-1.3pt
    ,shorten <=-1.3pt, bend right=15] (B) to (E);}%
  }
  \tikzset{%
    CD/.pic={%
      \hoLes%
    \draw[draw=darkgray, line width=\lW,cap=round,shorten >=-1.3pt
    ,shorten <=-1.3pt] (C)--(D);}%
  }
  \tikzset{%
    ALLvert/.pic={%
      \hoLes%
    \draw[draw=darkgray, line width=\lW,cap=round,shorten >=-1.3pt ,shorten <=-1.3pt] (O)--(A);%
    \draw[draw=darkgray, line width=\lW,cap=round,shorten >=-1.3pt
    ,shorten <=-1.3pt, bend right=15] (B) to (E);%
    \draw[draw=darkgray, line width=\lW,cap=round,shorten >=-1.3pt ,shorten <=-1.3pt] (C)--(D);}%
  }
  \tikzset{%
    ALLhori/.pic={%
      \hoLes%
    \draw[draw=darkgray, line width=\lW,cap=round,shorten >=-1.3pt ,shorten <=-1.3pt] (O)--(A);%
    \draw[draw=darkgray, line width=\lW,cap=round,shorten >=-1.3pt
    ,shorten <=-1.3pt, bend right=15] (D) to (B);%
    \draw[draw=darkgray, line width=\lW,cap=round,shorten >=-1.3pt
    ,shorten <=-1.3pt, bend right=15] (E) to (C);}%
  }
  \tikzset{%
    ALLbent/.pic={%
      \hoLes%
    \draw[draw=darkgray, line width=\lW,cap=round,shorten >=-1.3pt ,shorten <=-1.3pt] (O)--(A);%
    \draw[draw=darkgray, line width=\lW,cap=round,shorten >=-1.3pt ,shorten <=-1.3pt] (D)--(E);%
    \draw[draw=darkgray, line width=\lW,cap=round,shorten >=-1.3pt ,shorten <=-1.3pt] (B)--(C);}%
  }
  \tikzset{%
    OvoidO/.pic={%
      \hoLes%
    \draw[draw=darkgray, line width=\lW,cap=round,shorten >=-1.3pt ,shorten <=-1.3pt] (O)--(A); %
    \draw[draw=darkgray, line width=\lW,cap=round,shorten >=-1.3pt ,shorten <=-1.3pt] (O)--(B); %
    \draw[draw=darkgray, line width=\lW,cap=round,shorten >=-1.3pt ,shorten <=-1.3pt] (O)--(C); %
    \draw[draw=darkgray, line width=\lW,cap=round,shorten >=-1.3pt ,shorten <=-1.3pt] (O)--(D); %
    \draw[draw=darkgray, line width=\lW,cap=round,shorten >=-1.3pt ,shorten <=-1.3pt] (O)--(E);%
  }}
  \tikzset{%
    OvoidNO/.pic={%
      \hoLes%
    \draw[draw=darkgray, line width=\lW,cap=round,shorten >=-1.3pt ,shorten <=-1.3pt] (O)--(A); %
    \draw[draw=darkgray, line width=\lW,cap=round,shorten >=-1.3pt ,shorten <=-1.3pt] (A)--(B); %
    \draw[draw=darkgray, line width=\lW,cap=round,shorten >=-1.3pt
    ,shorten <=-1.3pt, bend right=15] (C) to (A); %
    \draw[draw=darkgray, line width=\lW,cap=round,shorten >=-1.3pt
    ,shorten <=-1.3pt, bend right=15] (A) to (D); %
    \draw[draw=darkgray, line width=\lW,cap=round,shorten >=-1.3pt ,shorten <=-1.3pt] (A)--(E);%
  }}

\tikzset{%
    pOvoidNO/.pic={%
      \hoLes%
    \draw[draw=darkgray, line width=\lW,cap=round,shorten >=-1.3pt
    ,shorten <=-1.3pt, bend right=15] (C) to (A); %
    \draw[draw=darkgray, line width=\lW,cap=round,shorten >=-1.3pt ,shorten <=-1.3pt] (C)--(D); %
    \draw[draw=darkgray, line width=\lW,cap=round,shorten >=-1.3pt
    ,shorten <=-1.3pt, bend right=15] (A) to (D); %
  }}
  \tikzset{%
    pOvoidNo/.pic={%
      \hoLes%
    \draw[draw=darkgray, line width=\lW,cap=round,shorten >=-1.3pt ,shorten <=-1.3pt] (A)--(B); %
    \draw[draw=darkgray, line width=\lW,cap=round,shorten >=-1.3pt
    ,shorten <=-1.3pt, bend right=15] (B) to (E); %
    \draw[draw=darkgray, line width=\lW,cap=round,shorten >=-1.3pt ,shorten <=-1.3pt] (E)--(A); %
  }}
  \tikzset{%
    pOvoidOd/.pic={%
      \hoLes%
    \draw[draw=darkgray, line width=\lW,cap=round,shorten >=-1.3pt ,shorten <=-1.3pt] (O)--(B); %
    \draw[draw=darkgray, line width=\lW,cap=round,shorten >=-1.3pt
    ,shorten <=-1.3pt, bend right=15] (B) to (E); %
    \draw[draw=darkgray, line width=\lW,cap=round,shorten >=-1.3pt ,shorten <=-1.3pt] (E)--(O); %
  }}
  \tikzset{%
    pOvoidOu/.pic={%
      \hoLes%
    \draw[draw=darkgray, line width=\lW,cap=round,shorten >=-1.3pt ,shorten <=-1.3pt] (O)--(C); %
    \draw[draw=darkgray, line width=\lW,cap=round,shorten >=-1.3pt ,shorten <=-1.3pt] (C)--(D); %
    \draw[draw=darkgray, line width=\lW,cap=round,shorten >=-1.3pt ,shorten <=-1.3pt] (D)--(O); %
  }}

  \tikzset{%
    OASmall/.pic={%
      \hoLesSmall%
    \draw[draw=darkgray, line width=\lWSmall,cap=round,shorten >=-1.3pt ,shorten <=-1.3pt] (O)--(A);}%
  }
  \tikzset{%
    BESmall/.pic={%
      \hoLesSmall%
    \draw[draw=darkgray, line width=\lWSmall,cap=round,shorten >=-1.3pt
    ,shorten <=-1.3pt, bend right=15] (B) to (E);}%
  }
  \tikzset{%
    CDSmall/.pic={%
      \hoLesSmall%
    \draw[draw=darkgray, line width=\lWSmall,cap=round,shorten >=-1.3pt
    ,shorten <=-1.3pt] (C)--(D);}%
  }

  \tikzset{%
    ALLvertSmall/.pic={%
      \hoLesSmall%
    \draw[draw=darkgray, line width=\lWSmall,cap=round,shorten >=-1.3pt ,shorten <=-1.3pt] (O)--(A);%
    \draw[draw=darkgray, line width=\lWSmall,cap=round,shorten >=-1.3pt
    ,shorten <=-1.3pt, bend right=15] (B) to (E);%
    \draw[draw=darkgray, line width=\lWSmall,cap=round,shorten >=-1.3pt ,shorten <=-1.3pt] (C)--(D);}%
  }
  \tikzset{%
    ALLhoriSmall/.pic={%
      \hoLesSmall%
    \draw[draw=darkgray, line width=\lWSmall,cap=round,shorten >=-1.3pt ,shorten <=-1.3pt] (O)--(A);%
    \draw[draw=darkgray, line width=\lWSmall,cap=round,shorten >=-1.3pt
    ,shorten <=-1.3pt, bend right=15] (D) to (B);%
    \draw[draw=darkgray, line width=\lWSmall,cap=round,shorten >=-1.3pt
    ,shorten <=-1.3pt, bend right=15] (E) to (C);}%
  }
  \tikzset{%
    ALLbentSmall/.pic={%
      \hoLesSmall%
    \draw[draw=darkgray, line width=\lWSmall,cap=round,shorten >=-1.3pt ,shorten <=-1.3pt] (O)--(A);%
    \draw[draw=darkgray, line width=\lWSmall,cap=round,shorten >=-1.3pt ,shorten <=-1.3pt] (D)--(E);%
    \draw[draw=darkgray, line width=\lWSmall,cap=round,shorten >=-1.3pt ,shorten <=-1.3pt] (B)--(C);}%
  }

\newcommand{\Line}[2]{p_{#1}+p_{#2}}

\usepackage{charter}
\usepackage[T1]{fontenc}
\usepackage{hyperref} 

\addtokomafont{title}{\rmfamily}
\addtokomafont{section}{\rmfamily}
\addtokomafont{subsection}{\rmfamily}
\addtokomafont{minisec}{\normalfont\rmfamily}

\swapnumbers
\theoremstyle{plain}
\newtheorem{theo}{Theorem}[section]
\newtheorem{lemm}[theo]{Lemma}

\newtheorem{namet}[theo]{\myThmName}
\newenvironment{nthm}[1][\kern-.35em]{\edef\myThmName{#1}\begin{namet}}{\end{namet}}

\theoremstyle{definition}
\newtheorem{defi}[theo]{Definition}

\newtheorem{nota}[theo]{Notation}
\newtheorem{exam}[theo]{Example}
\newtheorem{exas}[theo]{Examples}

\newtheorem{rema}[theo]{Remark}
\newtheorem{rems}[theo]{Remarks}

\newtheorem{named}[theo]{\myThmName}
\newtheorem*{named*}{\myThmName}
\newenvironment{ndef}[1][\kern-.35em]{\edef\myThmName{#1}\begin{named}}{\end{named}}
\newenvironment{ndef*}[1][\kern-.35em]{\edef\myThmName{#1}\begin{named*}}{\end{named*}}

\newcommand{\coloneqq}{\mathrel{\mathop:}=}

\newcommand{\Char}{\operatorname{char}}

\let\phi\varphi

\newcommand{\set}[2]{\left\{{#1}\left|\vphantom{#1#2\strut}\right.\, 
                    {#2}\right\}}
\newcommand{\Aut}[1]{\mathrm{Aut}(#1)}
\newcommand{\Sym}[1]{\mathrm{Sym}(#1)}

\newcommand{\vN}[1]{\bm{#1}}
\newcommand{\opp}{\circ}
\newcommand{\DD}{\mathbb D}
\newcommand{\FF}{\mathbb F}
\newcommand{\KK}{\mathbb K}
\newcommand{\NN}{\mathbb N}
\newcommand{\PP}{\mathbb P}

\newcommand{\WW}{\mathbb W}

\newcommand{\cX}{\mathcal{X}}
\newcommand{\cW}{\mathcal{W}}

\newcommand{\PGL}[2][]{\mathrm{PGL}(\ifx#1\empty\else#1,\fi#2)}
\newcommand{\PgL}[2][]{\mathrm{P}\Gamma\mathrm{L}(\ifx#1\empty\else#1,\fi#2)}
\newcommand{\PG}[2]{\mathrm{PG}(\ifx\empty#1\else#1,\fi#2)}
\newcommand{\AG}[2]{\mathrm{AG}(\ifx\empty#1\else#1,\fi#2)}
\newcommand{\Gr}[2]{\mathrm{Gr}_{#1}(#2)}
\newcommand{\Fset}{S}
\newcommand{\OQ}[2]{\operatorname{Q}(#1,#2)}
\newcommand{\WQ}[1]{\operatorname{W}(#1)}
\title{Embeddings of the smallest generalized quadrangle via
  configuration theorems}%
\author{Norbert Knarr, Markus J. Stroppel}%
\begin{document}
\maketitle

\begin{abstract}
  \noindent%
  We prove a new configuration theorem in projective spaces.
  Using this, we characterize those projective
  embeddings of the smallest generalized quadrangle that are obtained
  by projections of non-planar embeddings. %
  In projective planes over fields of arbitrary characteristic, we
  construct examples of embeddings that are not obtained by such
  projections. 
\end{abstract}

\section{Introduction}

We consider embeddings of the smallest generalized quadrangle into
desarguesian projective spaces of dimension at least~$2$. %
The smallest generalized quadrangle has order~$2$, and thus $15$
points and $15$ blocks, with $3$ points per block and $3$ blocks per
point, see~\cite[3.1.1, 3.1.2, 5.2.3]{MR2508121}, \cite[1.4.2, 2.3.17,
7.5.2]{MR1725957}. %
There are various models for that geometry
(cp.~\cite[Sect.\,2]{MR1855790}), we mention the symplectic
quadrangle~$\WQ2$ consisting of all totally isotropic
subspaces of~$\FF_2^4$ with respect to a non-degenerate alternating
form on~$\FF_2^4$, and the orthogonal quadrangle~$\OQ42$ consisting of
all totally singular subspaces of~$\FF_2^5$ with respect to a
non-degenerate quadratic form on~$\FF_2^5$. %

We will use the following model (which essentially dates back to
Sylvester~\cite{Sylvester}):

\begin{ndef}[The duad-syntheme model]
  We take a set~$\Fset$ of size~$6$, and construct the following
  geometry $\WW \coloneqq (W,\cW,\in)$. The point set~$W$ consists of
  the \emph{duads} (i.e., subsets of size~$2$) in~$\Fset$, the
  set~$\cW$ of blocks consists of the \emph{synthemes} (i.e.,
  partitions into three duads) in~$\Fset$.
  See Figure~\ref{fig:isoDoilySylvester}.
\end{ndef}













\begin{figure}[h!]
  \centering
\begin{tikzpicture}[%
    scale=2.5, every node/.append style={circle, fill=none,
      draw=black, %
      inner sep=.8pt}]%

  \def\buttonMe{%
    \pic[rotate=-1*\myAngle*72] at (B\myAngle) {OA} ;%
    \pic[rotate=-1*\myAngle*72] at (A\myAngle) {BE} ;%
    \pic[rotate=-1*\myAngle*72] at (D\myAngle) {CD} ;%
  }
  \def\buttonYu{%
    \pic[rotate=-1*\myAngle*72] at (B\myAngle) {ALLvert} ;%
    \pic[rotate=-1*\myAngle*72] at (D\myAngle) {ALLbent} ;%
    \pic[rotate=-1*\myAngle*72] at (A\myAngle) {ALLhori} ;%
  }

  \def\r{0.809}
  \def\s{0.52}%
  \def\m{0.3}%

  \def\myDoily{%
    \node[coordinate] (A0) at (0,1) {A0} ;%
    \node[coordinate] (A1) at (.951,.309) {A1} ;%
    \node[coordinate] (A2) at (.58778,-.809) {A3} ;%
    \node[coordinate] (A3) at (-.58778,-.809) {A4} ;%
    \node[coordinate] (A4) at (-.951,.309) {A2} ;%

  \node[coordinate] (B0) at (0,-\r*1)            {B0} ;%
  \node[coordinate] (B1) at (-\r*.951,-\r*.309)  {B2} ;%
  \node[coordinate] (B2) at (-\r*.58778,\r*.809) {B4} ;%
  \node[coordinate] (B3) at ( \r*.58778,\r*.809) {B3} ;%
  \node[coordinate] (B4) at ( \r*.951,-\r*.309)  {B1} ;%

  \node[coordinate] (C0) at (0,-\m*1)            {C0} ;%
  \node[coordinate] (C1) at (-\m*.951,-\m*.309)  {C1} ;%
  \node[coordinate] (C2) at ( \m*.951,-\m*.309)  {C2} ;%
  \node[coordinate] (C3) at (-\m*.58778,\m*.809) {C3} ;%
  \node[coordinate] (C4) at ( \m*.58778,\m*.809) {C4} ;%

  \draw[line width=2pt] (C0) circle (\r-\m); %
  \draw[line width=2pt] (C1) circle (\r-\m); %
  \draw[line width=2pt] (C2) circle (\r-\m); %
  \draw[line width=2pt] (C3) circle (\r-\m); %
  \draw[line width=2pt] (C4) circle (\r-\m); %

    \draw[white, fill=white] (0,0) circle (\s); %

\draw[line width=2pt] (A0)--(A1); %
\draw[line width=2pt] (A1)--(A2); %
\draw[line width=2pt] (A2)--(A3); %
\draw[line width=2pt] (A3)--(A4); %
\draw[line width=2pt] (A4)--(A0); %
\draw[line width=2pt] (A0)--(B0); %
\draw[line width=2pt] (A1)--(B1); %
\draw[line width=2pt] (A2)--(B2); %
\draw[line width=2pt] (A3)--(B3); %
\draw[line width=2pt] (A4)--(B4); %

\node[draw=white,fill=white, minimum size=1em] (O) at (0,0) {}; %

\node (D0) at (0,-\s)              {} ;
\node (D1) at (-\s*.951,-\s*.309)  {} ;
\node (D2) at (-\s*.58778,\s*.809) {} ;
\node (D3) at (\s*.58778,\s*.809)  {} ;
\node (D4) at (-\s*-.951,-\s*.309) {} ;

\node (A0p) at (A0)  {} ;
\node (A1p) at (A1)  {} ;
\node (A2p) at (A2)  {} ;
\node (A3p) at (A3)  {} ;
\node (A4p) at (A4)  {} ;
         
\node (B0p) at (B0) {} ;
\node (B1p) at (B1) {} ;
\node (B2p) at (B2) {} ;
\node (B3p) at (B3) {} ;
\node (B4p) at (B4) {} ;
}

\myDoily 
\def\myAngle{0}%
\buttonMe%
\def\myAngle{1}%
\buttonMe%
\def\myAngle{2}%
\buttonMe%
\def\myAngle{3}%
\buttonMe%
\def\myAngle{4}%
\buttonMe%

\begin{scope}[cm={1,0,0,1,(3,0)}]%
  \myDoily
\def\myAngle{0}%
\buttonYu%
\def\myAngle{1}%
\buttonYu%
\def\myAngle{2}%
\buttonYu%
\def\myAngle{3}%
\buttonYu%
\def\myAngle{4}%
\buttonYu%
\end{scope}

\end{tikzpicture}
\caption[An isomorphism (left) and a duality (right) from Sylvester's
duad-syntheme geometry onto~$\WW$]%
{A picture of~$\WW$ (left) and of a duality (right); typical blocks are \\%
  $\smash{\vcenter{\hbox{%
  \begin{tikzpicture}[%
    scale=1.0, every node/.append style={circle, fill=lightgray,
      draw=black, %
      inner sep=.8pt}]%
    \pic at (-1.2,0) {ALLvertSmall} ;%
    \node[draw=none,fill=none] at (-.6,0) {${}=\bigl\{$};%
    \pic at (.7,0) {OASmall} ;%
    \node[draw=none,fill=none,anchor=north] at (0.3,0) {$,$};%
    \pic at (0,0) {BESmall} ;%
    \node[draw=none,fill=none,anchor=north] at (1.3,0) {$,$};%
    \pic at (1.4,0) {CDSmall} ;%
    \node[draw=none,fill=none] at (1.7,0) {$\bigr\}$};%
    \coordinate (bbc) at (current bounding box.center);%
      baseline=(bbc);
    \end{tikzpicture}}}}\hspace{-.5em}$, 
  $\smash{\vcenter{\hbox{%
  \begin{tikzpicture}[%
    scale=1.0, every node/.append style={circle, fill=lightgray,
      draw=black, %
      inner sep=.8pt}]%
    \pic at (-1.2,0) {ALLhoriSmall} ;%
    \node[draw=none,fill=none] at (-.6,0) {${}=\bigl\{$};%
    \pic[rotate=144] at (0,0) {BESmall} ;%
    \node[draw=none,fill=none,anchor=north] at (0.3,0) {$,$};%
    \pic[rotate=-144] at (1.4,0) {BESmall} ;%
    \node[draw=none,fill=none,anchor=north] at (1.0,0) {$,$};%
    \pic at (.7,0) {OASmall} ;%
    \node[draw=none,fill=none] at (1.7,0) {$\bigr\}$};%
    \coordinate (bbc) at (current bounding box.center);%
      baseline=(bbc);
    \end{tikzpicture}}}}\hspace{-.5em}$,
and \
  $\smash{\vcenter{\hbox{%
  \begin{tikzpicture}[%
    scale=1.0, every node/.append style={circle, fill=lightgray,
      draw=black, %
      inner sep=.8pt}]%
    \pic at (-1.2,0) {ALLbentSmall} ;%
    \node[draw=none,fill=none] at (-.6,0) {${}=\bigl\{$};%
    \pic at (.7,0) {OASmall} ;%
    \node[draw=none,fill=none,anchor=north] at (0.3,0) {$,$};%
    \pic[rotate=-72] at (0,0) {CDSmall} ;%
    \node[draw=none,fill=none,anchor=north] at (1.0,0) {$,$};%
    \pic[rotate=72] at (1.4,0) {CDSmall} ;%
    \node[draw=none,fill=none] at (1.7,0) {$\bigr\}$};%
    \coordinate (bbc) at (current bounding box.center);%
      baseline=(bbc);
    \end{tikzpicture}}}}\hspace{-.5em}$.}
\label{fig:isoDoilySylvester}
\end{figure}

\begin{rems}
  Among the generalized quadrangles, the geometry~$\WW$ is
  characterized (up to isomorphism) by the property that every block
  has exactly three points, and that every point is incident with
  exactly three blocks.  See~\cite[5.2.3]{MR2508121},
  or~\cite[Th.\,13]{MR2367763}.
  
  The group $\Aut\WW$ of all automorphisms obviously contains the
  group $\Sym\Fset \cong \Sym6$, in its natural action on duads and
  synthemes. In fact, this is already the whole automorphism
  group. This follows from general results (e.g.,
  see~\cite[4.6.1]{MR1725957}, or~\cite{MR745871}); for our small
  example, one can also give a direct proof (e.g.,
  see~\cite[4.2]{MR3135960}).
\end{rems}

\begin{defi}  
  Let~$V$ be a vector space over some (not necessarily commutative)
  field~$\KK$. Consider the projective space $\PG{}V$, with point
  set~$\Gr1{V}$ and line set~$\Gr2{V}$ consisting of the $1$- and
  $2$-dimensional vector subspaces of~$V$, respectively. %
  An \emph{embedding} %
  of an incidence geometry $(X,\cX,\in)$
  into $\PG{}{V}$ is an injective map $\eta\colon X\to\Gr1V$ of points
  such that for each block $B\in\cX$ the set $\set{x^\eta}{x\in B}$ is
  contained in some line $B^\lambda\in\Gr2V$ of $\PG{}V$, and that the
  resulting map $\lambda\colon\cX\to\Gr2V$ is injective.
\end{defi}

\begin{nota}\label{vonNeumann}
  We use von Neumann's set-theoretic construction of the set~$\NN$ of natural
  numbers (i.e., non-negative integers) but introduce a typographic reminder.
  For each~$n$, let $\vN n \coloneqq \set{i\in\NN}{i<n}$ be the set of
  predecessors of~$n$. For $i\in\NN$ and any set~$X$, we will denote by
  $\binom{X}i$ the set of all subsets of size~$i$ in~$X$.

  We will frequently use elements of $\binom X2$ as indices in names
  of points. For the sake of readability, we write $p_{ij}$ instead
  of~$p_{\{i,j\}}$. %
  Note that $p_{ji} = p_{ij}$.
\end{nota}

\section{Configuration theorems}

Roughly speaking, a configuration theorem (``Schlie\ss ungssatz'',
see~\cite{MR0008892}, \cite[1.4]{MR0073211}) in an incidence geometry
(e.g., a projective space) starts with certain given objects (e.g.,
points, lines) satisfying certain incidence properties, adds some
objects (joining lines, intersection points) and asserts that certain
incidence properties are valid. We refer to~\cite[1.4]{MR0073211} for
a thorough general discussion. Here we recall a famous example.

\begin{nthm}[Desargues' Theorem]
  \label{desargues}  
  Start with $6$ mutually distinct points $p_{03}$, $p_{04}$,
  $p_{13}$, $p_{14}$, $p_{23}$, $p_{24}$, in a projective space~$\PP$
  of dimension at least~$3$. %
  For $i,j\in\{0,1,2\}$ with $i\ne j$, and $k\in\{3,4\}$, form the
  joining lines $L_{i34} \coloneqq p_{i3}\vee p_{i4}$ and
  $L_{ijk} \coloneqq p_{ik}\vee p_{jk}$.
  
  If the lines $L_{034}$, $L_{134}$, $L_{234}$ are mutually distinct
  and pass through a common point~$p_{34}$ then each one of the three
  pairs $(L_{ij3},L_{ij4})$ of lines has an intersection point,
  denoted by~$p_{ij}$. Those three intersection points are incident
  with a common line, denoted by~$L_{012}$.
\end{nthm}

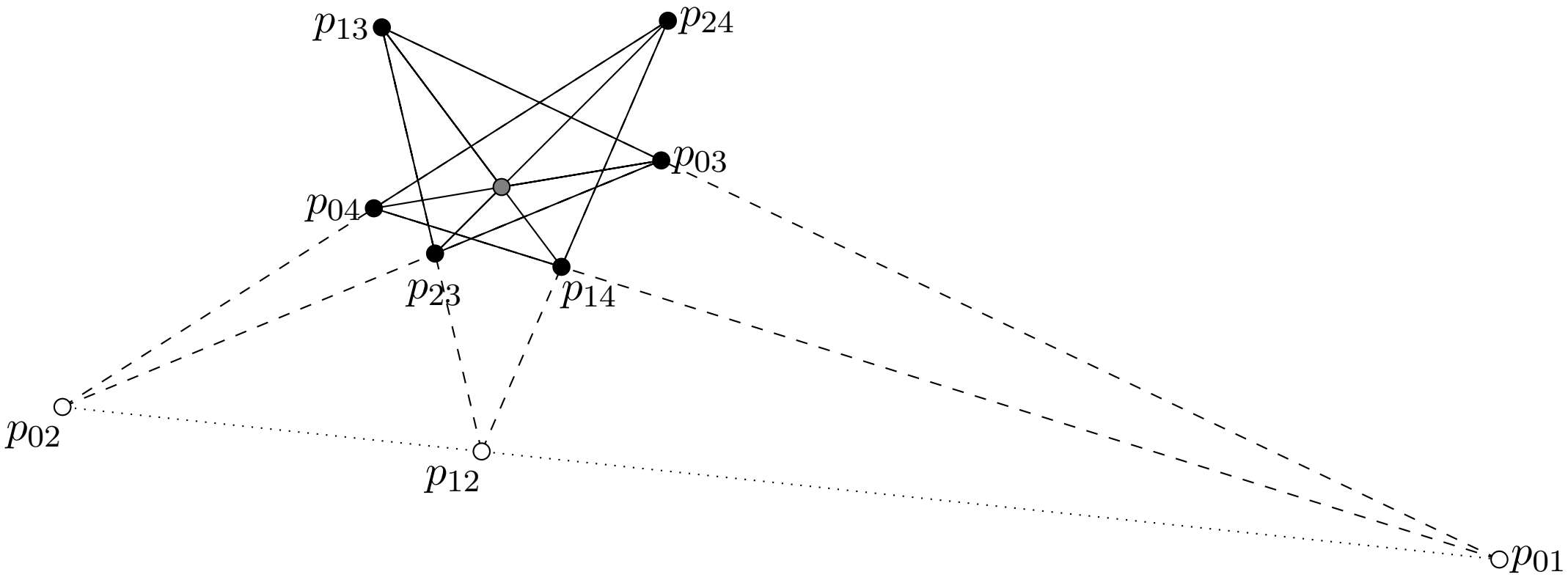
\begin{figure}[h]
  \centering
  \begin{tikzpicture}[%
  scale=1.2, every node/.append style={circle, 
    fill=none,
    draw=black, %
      inner sep=1.5pt
    }]%

    \node[coordinate] (p34) at (0.0,0.0) {} ;%
    \node[coordinate] (p03) at (1.2,0.2) {} ;%
    \node[coordinate] (p13) at (-0.9,1.2) {} ;%
    \node[coordinate] (p23) at (-.5,-.5) {} ;%
    \node[coordinate] (p04) at ($(p34)!-0.8!(p03)$) {} ;%
    \node[coordinate] (p14) at ($(p34)!-0.5!(p13)$) {} ;%
    \node[coordinate] (p24) at ($(p34)!-2.5!(p23)$) {} ;%

    
    \draw (p34)--(p03)--(p04) ; %
    \draw (p34)--(p13)--(p14) ; %
    \draw (p34)--(p23)--(p24) ; %

    \draw (p03)--(p13) ; %
    \draw (p03)--(p23) ; %
    \draw (p23)--(p13) ; %

    \draw (p04)--(p14) ; %
    \draw (p04)--(p24) ; %
    \draw (p24)--(p14) ; %

    \node[coordinate] (p02) at (intersection of p03--p23 and p04--p24) {} ;%
    \node[coordinate] (p12) at (intersection of p13--p23 and p14--p24) {} ;%
    \node[coordinate] (p01) at (intersection of p03--p13 and p04--p14) {} ;%

    \draw[dashed] (p01)--(p03)--(p13) ; %
    \draw[dashed] (p01)--(p04)--(p14) ; %
    \draw[dashed] (p02)--(p03)--(p23) ; %
    \draw[dashed] (p02)--(p04)--(p24) ; %
    \draw[dashed] (p12)--(p13)--(p23) ; %
    \draw[dashed] (p12)--(p14)--(p24) ; %
    \draw[dotted] (p01)--(p12)--(p02) ; %

    \node[fill=white] at (p01) {}; 
    \node[fill=white] at (p02) {}; 
    \node[fill=black] at (p03) {}; 
    \node[fill=black] at (p04) {}; 
    \node[fill=white] at (p12) {}; 
    \node[fill=black] at (p13) {}; 
    \node[fill=black] at (p14) {}; 
    \node[fill=black] at (p23) {}; 
    \node[fill=black] at (p24) {}; 
    \node[fill=gray]  at (p34) {}; 

    \node[draw=none, anchor=west] at (p01) {$p_{01}$} ;
    \node[draw=none, anchor=north east] at (p02) {$p_{02}$} ;
    \node[draw=none, anchor=west] at (p03) {$p_{03}$} ;
    \node[draw=none, anchor=east] at (p04) {$p_{04}$} ;
    \node[draw=none, anchor=north east] at (p12) {$p_{12}$} ;
    \node[draw=none, anchor=east] at (p13) {$p_{13}$} ;
    \node[draw=none, anchor=north west] at (p14) {$p_{14}$} ;
    \node[draw=none, anchor=north] at (p23) {$p_{23}$} ;
    \node[draw=none, anchor=west] at (p24) {$p_{24}$} ;
  \end{tikzpicture}
  \caption{Desargues' Theorem. The (gray) point $p_{34}$ is not labeled.}
  \label{fig:desargues}
\end{figure}

One may interpret Desargues' Theorem, as follows (cp. Levi's
construction~\cite[IV,\,\S1]{55.0351.03}). %
Consider the  subgeometry
$\DD' \coloneqq \left(\binom{\vN5}2\smallsetminus\binom{\vN3}2,
  \binom{\vN5}3\smallsetminus \vN3,
  \subset\right)$
in 
$\DD \coloneqq \left(\binom{\vN5}2,\binom{\vN5}3,\subset\right))$. %
Then Desargues' Theorem~\cite[pp.\,336-337]{Desargues-Bosse} asserts
that every embedding of~$\DD'$ into a projective space of dimension at
least three extends to an embedding of~$\DD$. %
For a modern proof, see~\cite[Kap.\,IV, \S\,9, Satz\,2,
p.\,128--130]{MR420408} or~\cite[2.7.1]{MR1629468}.

\goodbreak%
\begin{ndef}[Remarks on the proof of Desargues' Theorem]
  \label{lifting}
  If the three lines $L_{034}$, $L_{134}$, $L_{234}$
  in~\ref{desargues} are not contained in a plane then the assertion
  of~\ref{desargues} follows from an application of a fundamental
  axiom (named after Veblen-Young, see~\cite{MR1506049}) of projective
  geometry; the line $L_{012}$ is then just the intersection of the
  two planes spanned by $\{p_{03},p_{13},p_{23}\}$ and
  $\{p_{04},p_{14},p_{24}\}$, respectively.

  If $L_{034}$, $L_{134}$, $L_{234}$ are contained in a plane~$\pi$
  then all the points in question exist, but lie in~$\pi$. %
  We follow~\cite[4.3.1]{MR1278261}. %
  In~$\PP$, we choose a point~$z$ outside~$\pi$, a point $p'_{03}$ on
  the line $p_{03}\vee z$ different from~$p_{03}$ and from~$z$, and
  define $p'_{04} \coloneqq (p_{04}\vee z)\wedge(p'_{03}\vee
  p_{34})$. Then the points $p'_{03}$, $p'_{04}$, $p_{13}$, $p_{14}$,
  $p_{23}$, $p_{24}$, satisfy the assumptions of~\ref{desargues}, and
  the lines $L'_{034}\coloneqq p'_{03}\vee p'_{04}$, $L_{134}$,
  $L_{234}$ are not contained in a plane. We obtain points~$p'_{01}$,
  $p'_{02}$ on a common line~$L'_{012}$ with~$p_{12}$.

  Projection from~$z$ onto the plane~$\pi$ maps $p'_{0j}$ to~$p_{0j}$,
  for each $j\in\{1,2,3,4\}$, and fixes all other points. So $p_{01}$,
  $p_{02}$ and $p_{12}$ all lie on the line obtained by projection
  of~$L'_{012}$. 
\end{ndef}

\begin{figure}
  \centering
  \begin{tikzpicture}[%
    scale=.6, every node/.append style={circle, fill=white,
      draw=black, %
      inner sep=.0pt}]%

    \node[coordinate] (c) at (0.0,0.0) {} ;%
    \node[coordinate] (p04) at ( -3.0  ,  9.7) {} ;%
    \node[coordinate] (p15) at ( -3.21  ,  2.32) {} ;%
    \node[coordinate] (p24) at ( -6.09  , -3.2 ) {} ;%
    \node[coordinate] (p35) at (  0.839 ,  2.255) {} ;%
    \node[coordinate] (p05) at ($(c)!-.6!(p04)$) {} ;%
    \node[coordinate] (p14) at ($(c)!-1.8!(p15)$) {} ;%
    \node[coordinate] (p25) at ($(c)!-.7!(p24)$) {} ;%
    \node[coordinate] (p34) at ($(c)!4.5!(p35)$) {} ;%

    \node[coordinate] (p01) at (intersection of p24--p35 and p34--p25) {} ;%
    \node[coordinate] (p02) at (intersection of p14--p35 and p34--p15) {} ;%
    \node[coordinate] (p03) at (intersection of p14--p25 and p24--p15) {} ;%
    \node[coordinate] (p12) at (intersection of p04--p35 and p34--p05) {} ;%
    \node[coordinate] (p13) at (intersection of p04--p25 and p24--p05) {} ;%
    \node[coordinate] (p23) at (intersection of p04--p15 and p14--p05) {} ;%

    \node[coordinate] (p45) at (intersection of p01--p23 and p02--p13) {} ;%

    \draw[densely dashed, gray] (p04) -- (p05) ;%
    \draw[densely dashed, gray] (p14) -- (p15) ;%
    \draw[densely dashed, gray] (p25) -- (p24) ;%
    \draw[densely dashed, gray] (p34) -- (c) ;%

    \draw[very thick] (p04) -- (p15) ; %
    \draw[very thick] (p04) -- (p25) ; %
    \draw[very thick] (p04) -- (p35) ; %
    \draw[very thick] (p14) -- (p05) ; %
    \draw[very thick] (p14) -- (p25) ; %
    \draw[very thick] (p14) -- (p35) ; %
    \draw[very thick] (p24) -- (p05) ; %
    \draw[very thick] (p24) -- (p15) ; %
    \draw[very thick] (p24) -- (p35) ; %
    \draw[very thick] (p34) -- (p05) ; %
    \draw[very thick] (p34) -- (p15) ; %
    \draw[very thick] (p34) -- (p25) ; %

    \draw[black] (p04) -- (p15) -- (p23) ; %
    \draw[black] (p04) -- (p25) -- (p13) ; %
    \draw[black] (p04) -- (p35) -- (p12) ; %
    \draw[black] (p14) -- (p05) -- (p23) ; %
    \draw[black] (p14) -- (p25) -- (p03) ; %
    \draw[black] (p14) -- (p35) -- (p02) ; %
    \draw[black] (p24) -- (p05) -- (p13) ; %
    \draw[black] (p24) -- (p15) -- (p03) ; %
    \draw[black] (p24) -- (p35) -- (p01) ; %
    \draw[black] (p34) -- (p12) -- (p05) ; %
    \draw[black] (p34) -- (p02) -- (p15) ; %
    \draw[black] (p34) -- (p01) -- (p25) ; %


    \draw[densely dotted, black] (p01) -- (p45) -- (p23) ;%
    \draw[densely dotted, black] (p02) -- (p45) -- (p13) ;%
    \draw[densely dotted, black] (p03) -- (p45) -- (p12) ;%

    \draw[draw=white, line width=2pt] (p34) -- (p15) ; %
    \draw[very thick] (p34) -- (p15) ; %
    \draw[draw=white, line width=2pt] (p34) -- (p05) ; %
    \draw[very thick] (p34) -- (p05) ; %

    \node[fill=black] at (p01) {\color{white}\tiny${01}$} ;%
    \node[fill=black] at (p02) {\color{white}\tiny${02}$} ;%
    \node[fill=black] at (p03) {\color{white}\tiny${03}$} ;%
    \node[fill=black] at (p12) {\color{white}\tiny${12}$} ;%
    \node[fill=black] at (p13) {\color{white}\tiny${13}$} ;%
    \node[fill=black] at (p23) {\color{white}\tiny${23}$} ;%

    \node at (p04) {\tiny${04}$} ;%
    \node at (p14) {\tiny${14}$} ;%
    \node at (p24) {\tiny${24}$} ;%
    \node at (p34) {\tiny${34}$} ;%
    \node at (p05) {\tiny${05}$} ;%
    \node at (p15) {\tiny${15}$} ;%
    \node at (p25) {\tiny${25}$} ;%
    \node at (p35) {\tiny${35}$} ;%
    
    \node[fill=lightgray,rectangle,minimum width=1.5ex,minimum height=1.5ex] at (p45) {\tiny${45}$};%
    \node[fill=white, minimum size=6pt] at (c) {\tiny${c}$};%
  \end{tikzpicture}
  \caption{The configuration theorem of~\ref{extendCentralAffineDoily}.}
  \label{fig:embed-centered}
\end{figure}
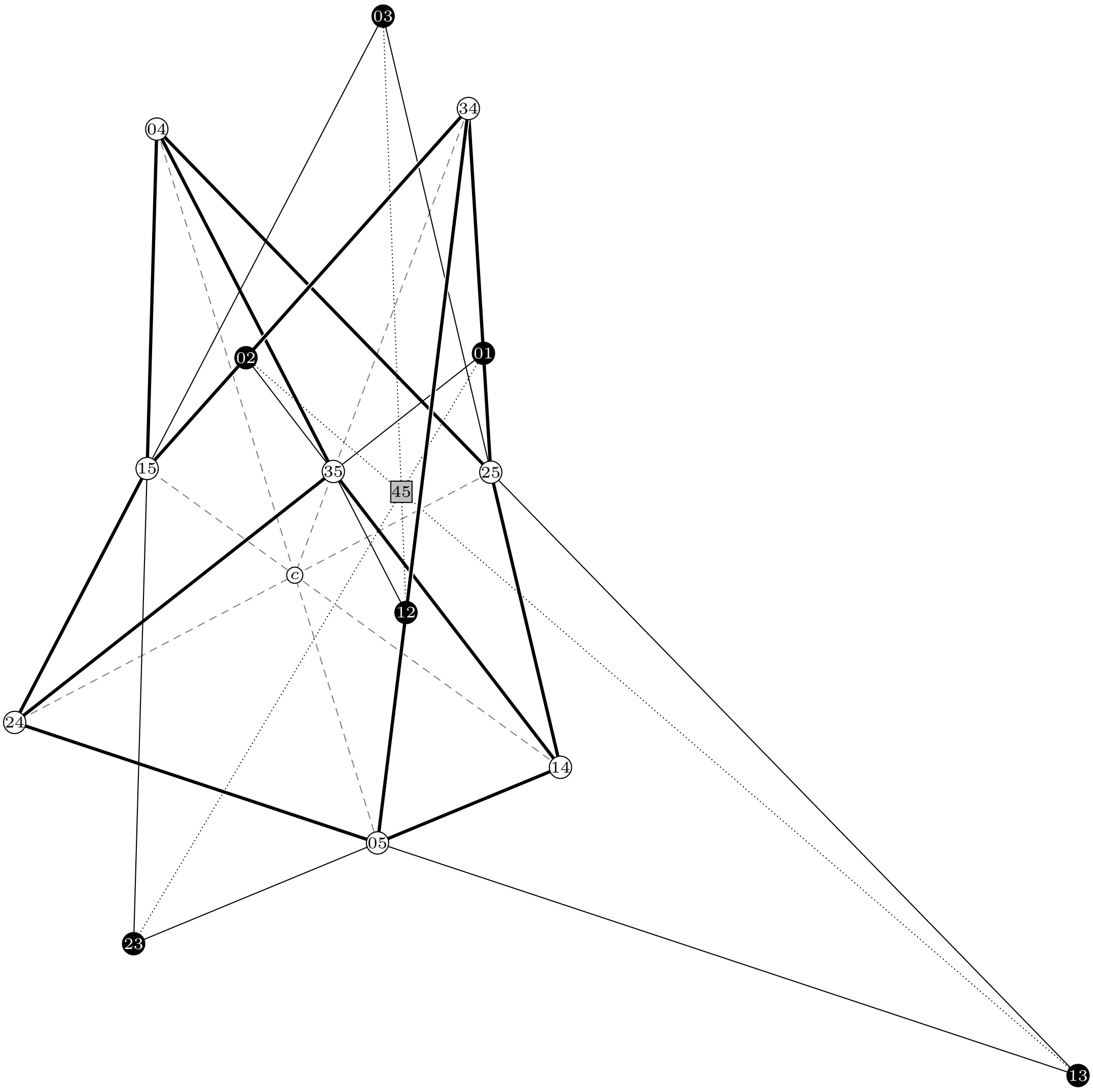

We give another configuration theorem which, as far as we know, has
not been studied in detail up to now
(cp. Figure~\ref{fig:embed-centered}).

\begin{theo}\label{extendCentralAffineDoily}
  In a desarguesian projective space~$\PP$, let\/ %
  $p_{04}$, $p_{14}$, $p_{24}$, $p_{34}$, %
  $p_{05}$, $p_{15}$, $p_{25}$, $p_{35}$ be eight mutually distinct
  points such that the following hold.
  \begin{enumerate}
  \item\label{distinctDiagonals}%
    For each $\{i,j\}\in\binom{\vN4}2$, none of the points $p_{j4}$,
    $p_{j5}$ lies on the line $p_{i4}\vee p_{i5}$. 
  \item\label{centered}%
    The four lines $p_{i4}\vee p_{i5}$ share a point~$c$.
  \item\label{distinctLines}%
    The twelve lines $p_{i4}\vee p_{j5}$, for
    $\{i,j\}\in\binom{\vN{4}}2$, are mutually distinct.
  \item\label{distinctPoints}%
    The six points
    $p_{km}\coloneqq (p_{i4}\vee p_{j5})\wedge(p_{i5}\vee p_{j4})$,
    for $\{i,j,k,m\} = \{0,1,2,3\}$, are mutually distinct, and no
    three of them are collinear.
  \end{enumerate}
  Then the three lines $p_{ij}\vee p_{km}$, for
  $\{i,j,k,m\} = \{0,1,2,3\}$, share a point~$p_{45}$.
\end{theo}

\begin{proof}
  A synthetic argument can be based, essentially, on the Veblen-Young
  axiom and Desargues' theorem. %
  We use coordinates because the explicit description will be helpful
  (e.g., in~\ref{interpretAsEmbedding},
  in~\ref{rems:JeffHendrikResult}, and
  in~\cite{KnarrStroppel-generalizedDesargues-arXiv}) to give an important
  embedding of the smallest generalized quadrangle~$\WW$ explicitly. %
  The projective space is isomorphic to the projective space over some
  (not necessarily commutative) field~$\FF$.
  
  Using a lifting as in~\ref{lifting} (twice, if necessary), we
  may assume that the points $p_{04}$, $p_{14}$, $p_{24}$,
  $p_{34}$, and~$c$ span a projective space of
  dimension~$4$. Every other point involved is in that space. We
  introduce homogeneous coordinates from the vector space~$\FF^5$;
  as representatives for the points $p_{04}$, $p_{14}$, $p_{24}$,
  $p_{34}$, and~$c$, we may choose any basis of~$\FF^5$.

  If $\Char\FF\ne2$, we use %
  $p_{04} = \FF(1,0,0,0,1)$, %
  $p_{14} = \FF(0,1,0,0,1)$, %
  $p_{24} = \FF(0,0,1,0,1)$, %
  $p_{34} = \FF(0,0,0,1,1)$,
  and $c = \FF(1,1,1,1,2)$. 

  Then %
  $p_{05} \in \FF(1,0,0,0,1) + \FF(1,1,1,1,2)$, %
  $p_{15} \in \FF(0,1,0,0,1) + \FF(1,1,1,1,2)$, %
  $p_{25} \in \FF(0,0,1,0,1) + \FF(1,1,1,1,2)$, %
  $p_{35} \in \FF(0,0,0,1,1) + \FF(1,1,1,1,2)$. %
  Replacing the representatives of $p_{04}$, $p_{14}$, $p_{24}$, and
  $p_{34}$ by suitable scalar multiples\footnote{ \ %
    I.e., up to applying a diagonal matrix with respect to the basis %
    $(1,0,0,0,1)$, %
    $(0,1,0,0,1)$, %
    $(0,0,1,0,1)$, %
    $(0,0,0,1,1)$.}, %
  we achieve $p_{05} = \FF(0,1,1,1,1)$, %
  $p_{15} = \FF(1,0,1,1,1)$, %
  $p_{25} = \FF(1,1,0,1,1)$, %
  $p_{35} = \FF(1,1,1,0,1)$.

  Now straightforward considerations yield %
  $p_{01} = \FF(0,0,1,1,0)$, %
  $p_{02} = \FF(0,1,0,1,0)$, %
  $p_{03} = \FF(0,1,1,0,0)$, %
  $p_{12} = \FF(1,0,0,1,0)$, %
  $p_{13} = \FF(1,0,1,0,0)$, %
  $p_{23} = \FF(1,1,0,0,0)$. %
  We find that the three lines $p_{ij}\vee p_{km}$, for
  $\{i,j,k,m\} = \{0,1,2,3\}$, share the point $p_{45} = \FF(1,1,1,1,0)$.

  We give a second possibility which works if $\Char\FF\ne3$ (in
  particular, if $\Char\FF=2$) using
  $p_{04} = \FF(0,1,1,1,0)$, %
  $p_{14} = \FF(1,0,1,1,0)$, %
  $p_{24} = \FF(1,1,0,1,0)$, %
  $p_{34} = \FF(1,1,1,0,0)$,
  and $c = \FF(2,2,2,2,1)$. 
  Then we achieve %
  $p_{05} = \FF(2,1,1,1,1)$, %
  $p_{15} = \FF(1,2,1,1,1)$, %
  $p_{25} = \FF(1,1,2,1,1)$, %
  $p_{35} = \FF(1,1,1,2,1)$, (upon again scaling the
  representatives for~$p_{i4}$, with $i\in\vN4$). So %
  $p_{01} = \FF(1,1,0,0,1)$, %
  $p_{02} = \FF(1,0,1,0,1)$, %
  $p_{03} = \FF(1,0,0,1,1)$, %
  $p_{12} = \FF(0,1,1,0,1)$, %
  $p_{13} = \FF(0,1,0,1,1)$, %
  $p_{23} = \FF(0,0,1,1,1)$, %
  and $p_{45} = \FF(1,1,1,1,2)$. %
\end{proof}

The lines (apart, possibly, from those assumed to pass through~$c$) that we use
in~\ref{extendCentralAffineDoily} contain exactly those triplets
$\{p_{ij},p_{km},p_{\ell n}\}$ where
$\bigl\{\{i,j\},\{k,m\},\{\ell,n\}\bigr\}$ is a syntheme. Thus we
have:

\begin{theo}\label{interpretAsEmbedding}
  In the situation of~\ref{extendCentralAffineDoily}, the point set
  $\set{p_{ij}}{\{i,j\}\in\binom{\vN6}2}$ constitutes an embedding
  of\/~$\WW$. If lifting was needed to obtain a configuration that spans
  a four-dimensional projective space, we project back, and obtain an
  embedding of~$\WW$ in the lower dimensional projective space. %
  \qed
\end{theo}

\begin{rems}\label{rem:equivalent}
  Both embeddings used in our proof of~\ref{extendCentralAffineDoily}
  are admissible if $\Char\FF\notin\{2,3\}$. For the two embeddings,
  we obtain the point sets
  \[
    X \coloneqq
    \left\{%
      \begin{array}{l}
        \FF(0,0,0,1,1), \ %
        \FF(0,0,1,0,1), \ %
        \FF(0,0,1,1,0), \ %
        \FF(0,1,0,0,1), \ %
        \FF(0,1,0,1,0), \\ %
        \FF(0,1,1,0,0), \ %
        \FF(1,0,0,0,1), \ %
        \FF(1,0,0,1,0), \ %
        \FF(1,0,1,0,0), \ %
        \FF(1,1,0,0,0), \\ %
        \FF(0,1,1,1,1), \ %
        \FF(1,0,1,1,1), \ %
        \FF(1,1,0,1,1), \ %
        \FF(1,1,1,0,1), \ %
        \FF(1,1,1,1,0) 
      \end{array}
    \right\}
  \]  
  and
  \[
    Y \coloneqq
    \left\{%
      \begin{array}{l}
    \FF(0,0,1,1,1), \ %
    \FF(0,1,0,1,1), \ %
    \FF(0,1,1,0,1), \ %
    \FF(0,1,1,1,0), \ %
    \FF(1,0,0,1,1), \\ %
    \FF(1,0,1,0,1), \ %
    \FF(1,0,1,1,0), \ %
    \FF(1,1,0,0,1), \ %
    \FF(1,1,0,1,0), \ %
    \FF(1,1,1,0,0), \\ %
    \FF(2,1,1,1,1), \ %
    \FF(1,2,1,1,1), \ %
    \FF(1,1,2,1,1), \ %
    \FF(1,1,1,2,1), \ %
    \FF(1,1,1,1,2)    %
      \end{array}
    \right\},
  \]
  respectively.  The matrix
  \[
    T \coloneqq \left(
      \begin{matrix}
        -1 & 1 & 1 & 1 & 1 \\
        1 & -1 & 1 & 1 & 1 \\
        1 & 1 & -1 & 1 & 1 \\
        1 & 1 & 1 & -1 & 1 \\
        1 & 1 & 1 & 1 & -1
      \end{matrix}
    \right)
  \]
  is invertible if $\Char\FF\notin\{2,3\}$, and induces a projective
  transformation that maps the set~$X$ onto~$Y$. So the two embeddings
  are equivalent in those cases.

  If $\Char\FF=2$ then $X$ is contained in a hyperplane, and we note
  that $c = \FF(1,1,1,1,0) = p_{45}$.  In that case, the set~$X$ forms
  the point set of an embedding of~$\WW$ into a projective space of
  dimension~$3$. %
  If $\FF=\FF_2$ then~$X$ gives an explicit realization of~$\WW$ as
  the symplectic quadrangle~$\WQ2$, %
  while~$Y$ gives the orthogonal quadrangle~$\OQ42$,
  see~\cite[3.1.1\,(iii),(i)]{MR2508121}. %

  In fact, the set $Y$ is then contained in the quadric with equation %
  \(%
  \sum_{0\le i\le j\le4}x_ix_j = 0 %
  \); %
  the alternating form for $X$ is induced by
  $\langle x|y\rangle \coloneqq \sum_{0\le i<j\le4}x_iy_j-x_jy_i$ on the
  hyperplane with equation $\sum_{0\le i\le4}x_i = 0$.
  
  If $\Char\FF=3$ then $Y$ is contained in a hyperplane, and forms the
  point set of an embedding of~$\WW$ into a projective space of
  dimension~$3$. Again, we have $c = p_{45}$. 
\end{rems}

The assumption that the four lines in
\ref{extendCentralAffineDoily}\ref{centered} share a point is
automatically satisfied if the configuration is not contained in any
plane:

\begin{lemm}\label{nonPlanarIsCentral}
  Let\/ %
  $p_{04}$, $p_{14}$, $p_{24}$, $p_{34}$, %
  $p_{05}$, $p_{15}$, $p_{25}$, $p_{35}$ be eight mutually distinct
  points in a desarguesian projective space~$\PP$.  Assume that the
  twelve lines $L_{i,j} \coloneqq p_{i4}\vee p_{j5}$ are mutually
  distinct for $\{i,j\}\in\binom{\vN{4}}2$, and that the six
  intersection points
  $p_{km}\coloneqq (p_{i4}\vee p_{j5})\wedge(p_{i5}\vee p_{j4})$, for
  $\{i,j,k,m\} = \{0,1,2,3\}$, exist. %
  Then either the eight given points are contained in a single plane,
  or the four lines $p_{i4}\vee p_{i5}$ share a point~$c$.
\end{lemm}
\begin{proof}
  For $i,j\in\vN4$ with $i\ne j$, the points
  $\{p_{i4}, p_{j4}, p_{i5}, p_{j5}\}$ span a plane in~$\PP$ because
  the lines $L_{i,j}$ and $L_{j,i}$ share a point.
  That plane contains the lines
  $D_i \coloneqq p_{i4}\vee p_ {i5}$ and
  $D_j \coloneqq p_{j4}\vee p_ {j5}$. So those two lines intersect in
  a point $d_{ij}$ which is uniquely determined by $\{i,j\}$ because
  we assume $L_{i,j} \ne L_{j,i}$.

  If there are $i,j,k\in\vN4$ with $d_{jk} \ne d_{ik}$ then
  $\{d_{ij},d_{jk},d_{ki}\}$ span a plane~$\pi$, and that plane
  contains $D_i$, $D_j$, and~$D_k$. Let $m$ be the element in
  $\vN4\smallsetminus\{i,j,k\}$. As the line~$D_m$ shares a point with each
  of the lines $D_i$, $D_j$, $D_k$, it contains at least two points
  of~$\pi$, and is thus contained in~$\pi$. %
  Then~$\pi$ contains 
  $\{p_{i4},p_{j4},p_{k4},p_{m4},p_{i5},p_{j5},p_{k5},p_{m5}\}$.
\end{proof}

\section{The graph of the cube}

\begin{nota}\label{notation}%
  Let $(C,E)$ be the vertex-edge graph of a cube, with $|C|=8$
  vertices and $|E|=12$ edges. %
  For $w\in C$, the \emph{opposite vertex} $w^\opp$ is the unique
  point at (graph theoretic) distance~$3$ in that graph. %
  For an edge $e=\{v,w\}\in E$, the \emph{opposite edge} is
  $e^\opp=\{v^\opp,w^\opp\}$. %
  We obtain a decomposition $C=T\cup T^o$ into two tetrads (sets
  of four vertices such that no two of them form an edge).
\end{nota}

Note that the graph $(C,E)$ is isomorphic, as an incidence geometry,
to the affine derivation $\WW^a = (W^a,\cW^a,\in)$ of~$\WW$ at any
point~$a$. The point set~$W^a$ of that affine derivation consists of
all points not on a block containing~$a$. The set~$\cW^a$ of blocks
consist of all those blocks that do not contain~$a$, each minus its
unique point not in~$W^a$ (i.e., on a common block with~$a$).

\begin{exam}
  The affine derivation $\WW^{\{4,5\}}$ has point set
  \[
    W^{\{4,5\}} = \set{\{i,4\}}{i\in\vN4} \cup \set{\{i,5\}}{i\in\vN4}
    .
  \]
  The given partition is the partition into opposite tetrads, in fact,
  we have $\{i,4\}^\opp = \{i,5\}$.
\end{exam}

We will use the representation $C = W^{\{4,5\}}$ with
$E = \set{\bigl\{\{i,4\},\{j,5\}\bigr\}}{\{i,j\}\in\binom{\vN4}2}$ for the graph
$(C,E)$, from now on.
  
\begin{defi}\label{def:centered}
  Let $\PP$ be a projective space, consider the vertex-edge graph
  $(C,E)$ of the cube, and an injective map~$\eta$ from~$C$ into the
  point set of~$\PP$ such that the resulting map~$\lambda$ mapping
  $\{u,v\}\in E$ to the line $u^\eta+v^\eta$ is injective, as well.

  We say that $C^\eta$ is \emph{centered} (at~$z$) if there is a
  point~$z$ in~$\PP$ such that the diagonal $u^\eta+u^{o\eta}$
  contains~$z$, for each $u\in C$. 
\end{defi}

\begin{exam}\label{embedFlat}
  We use coordinates from~$\FF_2^4$ for the projective
  space~$\PG3{\FF_2}$, and write $a=(a_0,a_1,a_2,a_3)$.  Mapping
  $a,x\in \FF_2^4$ to $a_3x_0+a_2x_1+a_1x_2+a_0x_3$ gives an
  alternating form~$f$, the symplectic quadrangle $\WW(f)$ with
  respect to that form is isomorphic to~$\WW$. 

  Consider $z=\FF_2(1,0,0,0)$. 
  The points of the affine derivation $\WW(f)^{z}$ are those in the
  affine space $\set{\FF_2x}{x_3=1}$. Using inhomogeneous coordinates
  $(x_0,x_1,x_2)$ for $\FF_2(x_0,x_1,x_2,1)$, we introduce %
  $q_{04} \coloneqq (0,0,0)$, %
  $q_{14} \coloneqq (1,0,1)$, %
  $q_{24} \coloneqq (1,1,0)$, %
  $q_{34} \coloneqq (1,1,1)$, %
  $q_{05} \coloneqq (1,0,0)$, %
  $q_{15} \coloneqq (0,0,1)$, %
  $q_{25} \coloneqq (0,1,0)$, %
  $q_{35} \coloneqq (0,1,1)$. %

  The~$12$ blocks of~$\WW(f)^z$ are then the sets
  $\{q_{i4},q_{j5}\}$ with $\{i,j\}\in\binom{\vN4}2$. The tetrads
  are $\set{q_{i4}}{i\in\vN4}$ and $\set{q_{i5}}{i\in\vN4}$,
  opposition is given by $q_{i4}^\opp = q_{i5}$.

  In the affine space, opposite vertices are joined by a line in the
  parallel class represented by the point~$z$ at
  infinity. In order words, the map $\eta\colon \{i,k\} \mapsto
  q_{ik}$ from $C=W^{\{4,5\}}$ to the point space of~$\PG3{\FF_2}$ is
  as considered in~\ref{def:centered}; and $C^\eta$ is centered.
\end{exam}

The reader may wonder about the strange embedding of the cube in
$\AG3{\FF_2}$ obtained in~\ref{embedFlat}; a more natural choice of
edges would just use three parallel classes---but such a choice would
not satisfy the conditions in~\ref{extendCentralAffineDoily}. The
embedding in~\ref{embedFlat} is a \emph{flat} embedding in the sense
of~\cite[p.\,569]{MR2257084}: the points on blocks through a given
point are contained in a plane of~$\PG3{\FF_2}$.

\section{Embeddings of the smallest generalized quadrangle}
\label{sec:embeddings}

Embeddings of small generalized generalized polygons have been
studied in detail (e.g., see~\cite{MR2257084}). %
In particular, the following\footnote{ \ %
  In fact, this result is only stated for finite~$\KK$
  in~\cite{MR1806877}, but the proof is valid for all~$\KK$.} %
has been proved (\cite{MR1806877}, see~\cite[p.\,571]{MR2257084}).

\begin{theo}\label{JeffHendrikResult}
  \begin{enumerate}
  \item If\/ $\eta$ is an embedding of\/~$\WW$ into a projective space
    then $W^\eta$ generates a subspace of dimension at most~$4$.
  \item\label{universal}%
    For every field\/~$\KK$, there is an embedding~$\eta_4$ of\/~$\WW$
    into $\PG4\KK$ such that $W^{\eta_4}$ generates~$\PG4\KK$. Up to
    projective transformations of\/~$\PG4\KK$, that embedding is
    unique. 
  \item\label{projectable}%
    If\/ $\eta$ is an embedding of\/~$\WW$ into $\PG3\KK$ such that
    $W^{\eta}$ generates~$\PG3\KK$ then $\eta$ is obtained by
    projecting $W^{\eta_4}$ from a suitable point. %
    \qed
  \end{enumerate}
\end{theo}

\begin{rems}\label{rems:JeffHendrikResult}
  If $\eta\colon\WW\to\PP$ is an embedding into a Desarguesian
  projective space~$\PP$, we write $p_{ij}\coloneqq \{i,j\}^\eta$, for
  each $\{i,j\}\in W = \binom{\vN6}2$. %
  Then the points %
  $p_{04}$, $p_{14}$, $p_{24}$, $p_{34}$, %
  $p_{05}$, $p_{15}$, $p_{25}$, $p_{35}$ satisfy the assumptions
  in~\ref{extendCentralAffineDoily}, except possibly for
  assumption~\ref{extendCentralAffineDoily}\ref{centered}.
  From~\ref{nonPlanarIsCentral} we know that
  assumption~\ref{extendCentralAffineDoily}\ref{centered} is satisfied
  if said eight points are not contained in any plane. %
  If they are, the whole set~$W^\eta$ is contained in that plane.

  We note that the result in~\ref{extendCentralAffineDoily} yields the
  embedding~$\eta_4$ if the points $p_{04}$, $p_{14}$, $p_{24}$,
  $p_{34}$, %
  $p_{05}$, $p_{15}$, $p_{25}$, $p_{35}$ generate $\PG4\KK$. %
Thus~\ref{extendCentralAffineDoily} gives an alternative proof
for~\ref{JeffHendrikResult}\ref{universal}\ref{projectable}. 
\end{rems}

Theorem~\ref{JeffHendrikResult} leaves open whether there are
embeddings of~$\WW$ in~$\PG2\KK$ are obtained via projection from
the embedding~$\eta_4$. In fact, at least one embedding has been
known where this is not the case
(see~\ref{complementHyperoval}). We give more examples in
Section~\ref{sec:dominantPlanarEmbeddings}.
Following~\cite{MR2241350}, such planar embeddings (not obtained
by projection from an embedding~$\psi$ such that~$\WW^\psi$
generates a projective space of dimension at least~$3$) are called
\emph{dominant}.

\enlargethispage{5mm}%
We combine~\ref{extendCentralAffineDoily}
and~\ref{JeffHendrikResult} to derive a characterization of
dominant planar embeddings.

\begin{theo}\label{characterizeDominant}
  An embedding~$\varepsilon$ of\/~$\WW$ in $\PG2\FF$ is obtained by
  projection of an embedding that spans a projective space of higher
  dimension if, and only if, one (and then each) affine derivation
  of\/~$\WW^\varepsilon$ has centered image under the embedding. %
  \qed
\end{theo}

If the centers of affine derivations exist for a given embedding then
they form an interesting configuration which generalizes both the
Veblen-Young configuration and the Desargues configuration.  Those
configurations
of centers are studied
in~\cite{KnarrStroppel-generalizedDesargues-arXiv}.

\section{Examples of dominant planar embeddings}
\label{sec:dominantPlanarEmbeddings}

In the present section, we give examples to show that in each
desarguesian projective plane with sufficiently many points,
there are dominant planar embeddings of~$\WW$.  Explicitly, the
construction in~\ref{complementHyperoval}, and our
results~\ref{twoPointRows},~\ref{dominantOddChar} below yield such
embeddings; see~\ref{characterizeDominant}.
We do not determine all possible planar embeddings. 

\begin{ndef}[Example: the hyperoval embedding]\label{complementHyperoval}
  The following is well known, see~\cite{MR824588}.

  In the projective plane $\PG2{\FF_4}$ over the field
  $\FF_4 = \{0,1,u,u^2\}$ of order~$4$, let $H$ be a hyperoval (i.e.,
  a non-degenerate conic together with its knot (\cite{MR54977},
  see~\cite[3.2.23]{MR0233275}). %
  Then $H$ consists of $(4+1)+1=6$ points.  Let $U$ be the set of
  points not in~$H$, so $|U|=4^2+4+1-(4+1+1) = 4^2-1 = 15$. Through
  each point $u\in U$, we have exactly $3 = 6/2$ secants (i.e., lines
  meeting~$H$ in two points). Each of these secants contains $5-2=3$
  elements of~$U$. The remaining two lines through~$u$ contain no
  point of~$H$. With the set $S$ of all secants of~$H$, we obtain the
  incidence geometry $(U,S,<)$. Labeling $s\in S$ by its intersection
  $\hat{s} \coloneqq s\cap H \in\binom{H}2$ and $u\in U$ by the
  partition~$\hat{u}\in\cW$ that is induced by the secants
  through~$u$, we easily see that $(U,S,\in)$ is isomorphic to (the
  dual of)~$\WW$.

  For any point $u\in U$, the points at distance~$4$ in $(U,S,<)$ are
  those that lie in one of the two lines through~$u$ that do not
  belong to~$S$. We write $T$, $T^o$ for the sets of points different
  from~$u$ in those two lines, respectively. %
  The $2\cdot4=8$ points in $T\cup T^o$ form the vertices of the cube
  obtained as affine derivation of $(U,S,<)$ at~$u$; the sets~$T$
  and~$T^o$ are the two tetrads.

  Consider $v,w\in T$. There is a unique line through $v$ different
  from $u+v$ and not in~$S$. That line meets~$T^o$ in a unique point:
  that point is~$v^o$. %
  The point $z \coloneqq (v+v^o)\cap(w+w^o)$ belongs to~$U$ (since
  $v+v^o$ is not a secant), and the two lines $v+v^o$ and $w+w^o$ are
  the only lines through~$z$ that are not secants. In particular, for
  any further point $x\in T$, the line $x+x^o$ does not pass
  through~$z$.

  We have thus seen  that $(U,S,<)$ is an embedding of~$\WW$ into
  $\PG2{\FF_4}$ such that none of the affine derivations is a centered
  cube in~$\PG2{\FF_4}$. In particular, this a dominant planar embedding.
\end{ndef}

Several characterizations of the hyperoval embedding
in~\ref{complementHyperoval} are given in~\cite{MR2473096}.

\enlargethispage{5mm}%
\begin{rema}\label{hyperovalAllAmbient}
  The hyperoval~$H$ in $\PG2{\FF_4}$ is unique, up to projective
  transformations. It contains~$6$ points, each of its points is the
  knot of the conic determined (and then formed) by the other five
  points. This yields that the stabilizer $\PGL[3]{\FF_4}_H$ is
  transitive on~$H$. The stabilizer~$\PGL[3]{\FF_4}_{H,p}$ of the
  point $p\in H$ then is the full stabilizer of the conic
  $H\smallsetminus\{p\}$. That group is $3$-transitive on
  $H\smallsetminus\{p\}$, so $\PGL[3]{\FF_4}_H$ is $4$-transitive
  on~$H$. Choosing the conic with three points in the Baer subplane
  $\PG2{\FF_2}$, we see that there exists a semilinear involution in
  $\PgL[3]{\FF_4}$ that fixes the three points and swaps the two
  points of the conic not in the Baer subplane. So $\PgL[3]{\FF_4}_H$
  is $5$-transitive on~$H$. Thus it is isomorphic to~$\Sym6$, and
  every automorphism of~$\WW$ is induced by an element of the
  stabilizer of~$H$.
\end{rema}

Under the hyperoval embedding~\ref{complementHyperoval}, there is
an affine derivation such that each one of the two corresponding
tetrads is contained in a line\footnote{ \ %
  In fact, each affine derivation has that property, because the
  stabilizer of~$H$ in $\PgL[3]{\FF_4}$ induces the full group of
  automorphisms on the embedded quadrangle,
  see~\ref{hyperovalAllAmbient}.  }. %

\begin{lemm}\label{centralPositionCollinear}
  Assume that\/~$p_{ik}$ with $i\in\vN{4}$ and\/ $k\in\{4,5\}$ are
  eight mutually distinct points in $\PG2\KK$ such that the lines
  $p_{i4}+p_{i5}$ share a point~$z$. If both $\set{p_{i4}}{i\in\vN4}$
  and\/ $\set{p_{i5}}{i\in\vN4}$ are collinear sets then the six
  intersection points $(p_{i4}+p_{j5})\cap(p_{j4}+p_{i5})$ lie on a
  line.
\end{lemm}
\begin{proof}
  There exists an axial involution with center~$z$ swapping the line
  that contains $\set{p_{i4}}{i\in\vN4}$ with the one that contains
  $\set{p_{i5}}{i\in\vN4}$. That involution then swaps~$p_{i4}$
  with~$p_{i5}$, and fixes each one of the six intersection points in
  question. So those points lie on the axis of the involution. 
\end{proof}

  \begin{figure}[h]
    \centering
    \begin{tikzpicture}[%
      xscale=3.4, %
      yscale=3.1, %
      every node/.append style={ellipse,
        draw=black,fill=white, %
        minimum size=1.5pt,inner sep=.5pt}%
      ]
      \node[coordinate] (O) at (0,0) {} ;%
      \node[coordinate] (P) at (0,2.5) {} ;%
      \node[coordinate] (04) at (3,0) {} ;%
      \node[coordinate] (05) at (3,3) {} ;%

      \node[coordinate] (14) at ($(O)!.85!(04)$) {} ;%
      \node[coordinate] (24) at ($(O)!.55!(04)$) {} ;%
      \node[coordinate] (34) at ($(O)!.10!(04)$) {} ;%
      \node[coordinate] (15) at ($(P)!.70!(05)$) {} ;%
      \node[coordinate] (25) at ($(P)!.56!(05)$) {} ;%
      \node[coordinate] (35) at ($(P)!.35!(05)$) {} ;%

      \node[coordinate] (23) at (intersection of 04--15 and 05--14) {};%
      \node[coordinate] (13) at (intersection of 04--25 and 05--24) {};%
      \node[coordinate] (12) at (intersection of 04--35 and 05--34) {};%
      \node[coordinate] (03) at (intersection of 14--25 and 15--24) {};%
      \node[coordinate] (02) at (intersection of 14--35 and 15--34) {};%
      \node[coordinate] (01) at (intersection of 24--35 and 25--34) {};%
      
      \draw[thick] ($(O)!1.2!(04)$) coordinate (O4') -- ($(O)!-.2!(04)$) coordinate (04') ;%
      \draw[thick] ($(P)!1.2!(05)$) coordinate (O5') -- ($(P)!-.2!(05)$) coordinate (05') ;

      \draw[gray] (04)--(15) ;%
      \draw[gray] (04)--(25) ;%
      \draw[gray] (04)--(35) ;%
      \draw[gray] (14)--(05) ;%
      \draw[gray] (14)--(25) ;%
      \draw[gray] (14)--(35) ;%
      \draw[gray] (24)--(05) ;%
      \draw[gray] (24)--(15) ;%
      \draw[gray] (24)--(35) ;%
      \draw[gray] (34)--(05) ;%
      \draw[gray] (34)--(15) ;%
      \draw[gray] (34)--(25) ;%


      \draw (04)--(25) ;%
      \draw (04)--(35) ;%
      \draw (24)--(05) ;%
      \draw (24)--(35) ;%
      \draw (34)--(05) ;%
      \draw (34)--(25) ;%
      

      \draw[double, gray] (01)--(02)--(03)--cycle ;%
      \draw[double] (01)--(12)--(13)--cycle ;%
      \draw[double, gray] (02)--(12)--(23)--cycle ;%
      \draw[double, gray] (03)--(13)--(23)--cycle ;%

      \node at (04) {\tiny$04$} ;%
      \node at (14) {\tiny$14$} ;%
      \node at (24) {\tiny$24$} ;%
      \node at (34) {\tiny$34$} ;%
      \node at (05) {\tiny$05$} ;%
      \node at (15) {\tiny$15$} ;%
      \node at (25) {\tiny$25$} ;%
      \node at (35) {\tiny$35$} ;%

      \node at (01) {\tiny$01$};%
      \node at (02) {\tiny$02$};%
      \node at (03) {\tiny$03$};%
      \node at (12) {\tiny$12$};%
      \node at (13) {\tiny$13$};%
      \node at (23) {\tiny$23$};%
    \end{tikzpicture}
    \caption{Pappus configurations: the lines $M_i$ are indicated by
      double strokes.}
    \label{fig:pappos}
  \end{figure}
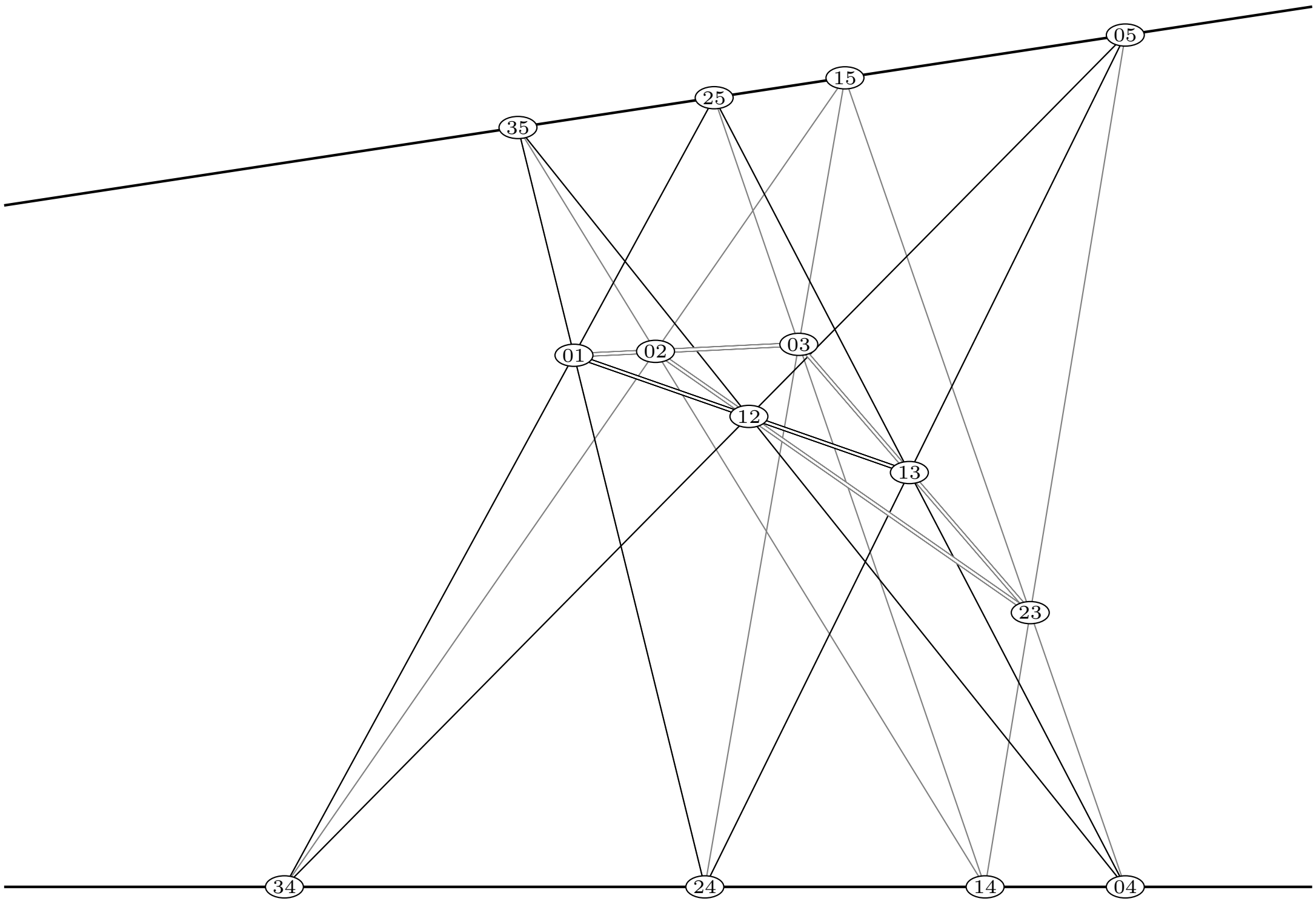

  \enlargethispage{5mm}
  \begin{exas}\label{PappusConfigurations}
  The following geometric construction yields embeddings of~$\WW$ in
  planes over fields of characteristic two such that each one of the
  two tetrads of some affine derivation is contained in a line.
  Thus it generalizes the hyperoval embedding~\ref{complementHyperoval}.
  
  Let~$\FF$ be a commutative field. In $\PG2\FF$, choose two
  lines~$L_4$ and~$L_5$. For $i\in\vN4$ and $k\in\{4,5\}$ choose
  $p_{ik}$ on~$L_k$ such that $p_{ik}$ is not on~$L_{9-k}$ and
  $p_{ik}\ne p_{jk}$ holds for $i\ne j$.  Define
  $p_{mn} \coloneqq (p_{i4}+p_{j5})\cap(p_{j4}+p_{i5})$ for
  $\{i,j,m,n\} = \{0,1,2,3\}$.

  For each $i\in\vN4$, we obtain a Pappus configuration (see
  Figure~\ref{fig:pappos}), and conclude that the three points
  $p_{mn}$ with $i\in\{m,n\}\in\binom{\vN4}2$ are contained in a
  line~$M_i$.  %
  The six points $p_{ij}$ with $\{i,j\}\in\binom{\vN4}2$ and the
  lines~$M_i$ with $i\in\vN4$ form a Veblen
  configuration~\cite{MR1280797}, see Figure~\ref{fig:veblen}.
  \begin{figure}[h]
    \centering
    \begin{tikzpicture}[%
      xscale=2, %
      yscale=1.0, %
      every node/.append style={ellipse,
        draw=black,fill=white, %
        minimum size=1.5pt,inner sep=0pt}%
      ]
      \node[coordinate] (01) at (-2,-0.2) {} ;%
      \node[coordinate] (03) at (0,0) {} ;%
      \node[coordinate] (23) at (1,-1.5) {} ;%
      \node[coordinate] (02) at ($(01)!.5!(03)$) {} ;%
      \node[coordinate] (13) at ($(03)!.5!(23)$) {} ;%
      \node[coordinate] (12) at (intersection of 01--13 and 02--23) {};%

      \draw (01)--(03) ;%
      \draw (01)--(13) ;%
      \draw (02)--(23) ;%
      \draw (03)--(23) ;%

      \node at (01)  {$01$};%
      \node at (03)  {$03$};%
      \node at (12)  {$12$};%
      \node at (13)  {$13$};%
      \node at (02)  {$02$};%
      \node at (23)  {$23$};%
    \end{tikzpicture}
    \caption{A Veblen configuration.}
    \label{fig:veblen}
  \end{figure}
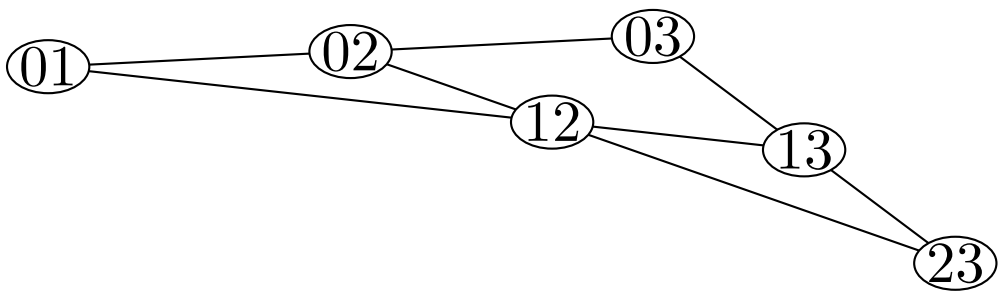

  For an embedding of $\WW$, we need a point $p_{45}$ lying on
  each one of the lines $p_{01}+p_{23}$, $p_{02}+p_{13}$, and
  $p_{03}+p_{12}$. This means that $p_{01}+p_{23}$ passes through
  $p_{45} \coloneqq (p_{02}+p_{13})\cap(p_{03}+p_{12})$. This
  happens if, and only if, the field~$\FF$ has characteristic~$2$.

  One has to make sure that the points $p_{ij}$ in the
  construction are mutually distinct, and that the lines
  $p_{01}+p_{23}$, $p_{02}+p_{13}$, and $p_{03}+p_{12}$ are
  mutually distinct.  If these conditions are satisfied, then the
  affine derivation will not be centered (as the points $p_{ij}$
  with $\{i,j\}\in\binom{\vN4}2$,
  see~\ref{centralPositionCollinear}), and we obtain a dominant
  planar embedding by~\ref{characterizeDominant}.

  \medskip {\bfseries Special case. }%
  Here is a geometric way to secure (in special cases) that we obtain
  an embedding of~$\WW$. %
  Choose the points $p_{ik}$ on $L_k$ in such a way that the three
  lines $p_{i4}+p_{i5}$ for $i\in\vN3$ pass through a point~$z$ not
  lying on $p_{34}+p_{35}$. Then the triangles
  $(p_{04},p_{15},p_{24})$ and $(p_{05},p_{14},p_{25})$ are in
  perspective from~$z$, and Desargues' Theorem asserts that the points
  $L_4\cap L_5$, $p_{23}$, and~$p_{03}$ lie on a line. That line then
  coincides with $M_3 = p_{23}+p_{03}$. %
  Our choice of $p_{34}$ and $p_{35}$ now implies that the lines
  $M_{i}$, with $i\in\vN4$, are mutually distinct. This yields that
  the points $p_{ij}$ are mutually distinct for
  $\{i,j\}\in\binom{\vN4}2$, and that the Veblen configurations
  considered above are non-degenerate. So the lines $p_{01}+p_{23}$,
  $p_{02}+p_{13}$, and $p_{03}+p_{12}$ are mutually distinct; they
  share a point if we assume $\Char\FF=2$.

  \goodbreak%
  Note that the special choice just described secures that we obtain
  an embedding of~$\WW$, but does not include the hyperoval
  embedding~\ref{complementHyperoval} because there the lines
  $p_{i4}+p_{i5}$ for $i\in\vN3$ do not share a point. In particular,
  our special choice yields some, but not all, embeddings of~$\WW$
  such that each one of the two tetrads of some affine derivation is
  contained in a line. 
\end{exas}

\begin{exas}\label{twoPointRows}
  We give a variant of~\ref{PappusConfigurations} in terms of
  coordinates. This will include (and generalize) the hyperoval
  embedding~\ref{complementHyperoval}.
  
  Let $\FF$ be a commutative field, and consider two lines $L,M$ in
  the projective plane $\PG2\FF$. The stabilizer~$\PGL[3]\FF_{L,M}$
  fixes the intersection point $L\cap M$, and acts two-transitively on
  $\Gr1L\smallsetminus\{L\cap M\}$. Moreover, the
  stabilizer~$\PGL[3]\FF_{L,M,a,b}$ of any two points $a,b<L$ with
  $a\ne L\cap M\ne b$ still acts two-transitively on
  $\Gr1M\smallsetminus\{L\cap M\}$. For our choice of tetrads, we may
  thus assume, without loss of generality, that
  $T=\{p_{04},p_{14},p_{24},p_{34}\}$ with
\[
  \begin{array}{*4{l}}
      p_{04} = \FF(0,0,1),
    & p_{14} =  \FF(1,0,1),
    & p_{24} =  \FF(\gamma,0,1),
    & p_{34} =  \FF(\delta,0,1), \\
      p_{05} =  \FF(0,1,0),
    & p_{15} =  \FF(1,1,0),
    & p_{25} =  \FF(\gamma',1,0),
    & p_{35} =  \FF(\delta',1,0);
  \end{array}
\]
here $\gamma,\delta,\gamma',\delta'\in\FF\smallsetminus\{0,1\}$ have
to be chosen in a suitable way\footnote{ \ %
  The lines $p_{04}+p_{05}$ and $p_{14}+p_{15}$ meet in the point
  $\FF(0,1,1)$. The special case of~\ref{PappusConfigurations} occurs
  if either $\gamma'=\gamma$ or $\delta'=\delta$ (but not both,
  see~\ref{centralPositionCollinear}).  }. %
First of all, we need ${\gamma\ne\delta}$ and $\gamma'\ne\delta'$. %
For each partition $\{0,1,2,3\} = \{i,j\}\cup\{k,m\}$, we define the
intersection point %
$p_{km} \coloneqq (p_{i4}+p_{j5})\cap(p_{j4}+p_{i5})$, 
and require that this yields six distinct points. Moreover, we require
that distinct partitions yield distinct joining lines
$(p_{ij}+p_{km})$, while the three lines thus obtained pass through a
single point~$p_{45}$.

A straightforward computation yields the intersection points as
\[
  \begin{array}{*2{l}}
p_{01} =   \FF(1,1,1), &
p_{12} =   \FF(1-\gamma \gamma' , 1-\gamma , 1-\gamma' ), \\
p_{02} =   \FF(\gamma \gamma' , \gamma , \gamma' ), &
p_{13} =   \FF(1-\delta \delta' , 1-\delta , 1-\delta' ), \\
p_{03} =   \FF(\delta \delta' , \delta , \delta' ), &
p_{23} =   \FF(\gamma \gamma'-\delta \delta' , \gamma-\delta , \gamma'-\delta' ),
  \end{array}
\]
respectively. %
It is easy to see that %
\[
  q \coloneqq \FF(1-\gamma\gamma'+\delta\delta', 1-\gamma+\delta, 1-\gamma'+\delta')
  \le (p_{12}+p_{03})\cap(p_{01}+p_{23}). %
\]
and that %
\[
  q' \coloneqq \FF(1-\gamma\gamma'-\delta\delta', 1-\gamma-\delta, 1-\gamma'-\delta')
  \le (p_{12}+p_{03})\cap(p_{02}+p_{13}),
\]
If the three lines in question are confluent then $q = q'$. %
Now $\Char\FF\ne2$ would imply
$q = \FF(\delta\delta',\delta,\delta') = p_{03}$. This is not allowed,
so we have $\Char\FF=2$. %

So we assume $\Char\FF=2$ now. %
The example in~\ref{complementHyperoval} is obtained if we choose
$\gamma' = u = \gamma^{-1}$ and $\delta' = u^2 = \delta^{-1}$, where
$u\in\FF_4\smallsetminus\{0,1\}$. %
Generalizing this, we put $\gamma' = \gamma^{-1}$ and
$\delta' = \delta^{-1}$
with any choice of
$\gamma,\delta\in\FF\smallsetminus\{0,1\}$ with $\gamma\ne\delta$. %

We do not discuss in detail any conditions on the parameters
$\gamma$, $\delta$, $\gamma'$, $\delta'$  that secure that the points
and lines in the construction are mutually distinct. For a
sufficiently large field, a feasible choice will always be possible.
\end{exas}

\begin{exas}\label{dominantOddChar}
  We indicate a construction of embeddings of two tetrads in pappian
  projective planes such that the tetrads are not centered, but the
  embedding of the affine derivation of~$\WW$ extends to an embedding
  of~$\WW$. %
  
  Let~$\FF$ be a commutative field with $\Char\FF\notin\{2,3\}$, and
  pick $x,y\in\FF\smallsetminus\{0,1,-1\}$ such that
  $y\notin\{x,-x\}$. %
  In homogeneous coordinates, we consider the points
  \[
    \begin{array}{*4l}
      p_{04}\coloneqq\FF(1,1,1),
      &p_{14}\coloneqq\FF(1,0,1),
      &p_{24}\coloneqq\FF(0,1,1),
      &p_{34}\coloneqq\FF(x,y,1),
      \\
      p_{05}\coloneqq\FF(-1,-1,1),
      &p_{15}\coloneqq\FF(-1,0,1),
      &p_{25}\coloneqq\FF(0,-1,1),
      &p_{35}\coloneqq\FF(y,x,1).
    \end{array}
  \]
  For any choice of $i,j\in\{i,j,k,m\} = \{0,1,2,3\}$, we compute the
  intersection points %
  \( p_{ij} \coloneqq (p_{k4}+p_{m5})\cap(p_{k5}+p_{m4}) \) %
  and the homogeneous coordinates for the joining line
  \( p_{ij}+p_{km} \).  %
  These three lines are confluent if, and only if, %
  \(%
  x^2 - 4xy + y^2 = 1 %
  \). %

  The parameters $x,y$ have to be chosen in such a way that none of
  the points or lines coincide. %
  Such choices are possible if the ground field is large enough (and
  its characteristic is neither~$2$ nor~$3$). %
  Explicit computations are given in %
  Section~\ref{appendixExplicit} below. %

  The fact that there do exist injective morphisms from~$\WW$ into
  projective planes that are not embeddings
  (see~\cite[9.3]{KnarrStroppel-generalizedDesargues-arXiv}) explains why
  considerable care is needed to ensure that no points and no blocks coincide. 
\end{exas}


\section{Appendix: explicit conditions}
\label{appendixExplicit}
Let~$\FF$ be a commutative field with $\Char\FF\notin\{2,3\}$, and
pick $x,y\in\FF\smallsetminus\{0,1,-1\}$ such that
$y\notin\{x,-x\}$. %
We explicitly give some of the computations needed
in~\ref{dominantOddChar}, starting from the points given there. 
The intersection points are obtained as %
\[
  \begin{array}{rcccl}
    p_{23} &\coloneqq& (p_{04}+p_{15})\cap(p_{05}+p_{14})&=&\FF(2,1,0),
    \\                                                 
    p_{01} &\coloneqq& (p_{24}+p_{35})\cap(p_{25}+p_{34})&=&\FF(2xy,x^2+y^2-x+y,-x^2+y^2+x+y),
    \\                                                 
    p_{13} &\coloneqq& (p_{04}+p_{25})\cap(p_{05}+p_{24})&=&\FF(1,2,0),
    \\                                                 
    p_{02} &\coloneqq& (p_{14}+p_{35})\cap(p_{15}+p_{34})&=&\FF(x^2+y^2+x-y,2xy,x^2-y^2+x+y),
    \\                                                 
    p_{12} &\coloneqq& (p_{04}+p_{35})\cap(p_{05}+p_{34})&=&\FF(2+x-y,2-x+y,x+y),
    \\                                                 
    p_{03} &\coloneqq& (p_{14}+p_{25})\cap(p_{15}+p_{24})&=&\FF(1,1,0);
    \\
  \end{array}
\]
then homogeneous coordinates for the joining lines are
\[
  \begin{array}{rclcrcl}
  p_{01}+p_{23} &=& \left(
                    \begin{matrix}
                      (x+y)(x-y-1)
                      \\
                      2(x+y)(1-x+y)
                      \\
                      2(-x^2+xy-y^2+x-y)
                    \end{matrix}\right)\FF,
    \\[4ex]
    p_{02}+p_{13} &=& \left(
                      \begin{matrix}
                        2(x+y)(x-y+1)
                        \\
                        (x+y)(-x+y-1)
                        \\
                        2(-x^2+xy-y^2-x+y)
                      \end{matrix}
                      \right)\FF,
&&
    p_{03}+p_{12} &=& \left(
                      \begin{matrix}
                        -x-y
                        \\
                        x+y
                        \\
                        2(x-y)
                      \end{matrix}
                      \right)\FF .
  \end{array}
\]
These three lines are confluent if, and only if,
\[
  \begin{array}{rcl}
    0 &=& \det\left(
    \begin{matrix}
 (x+y)(x-y-1)	    & 2(x+y)(x-y+1)	  & -x-y   \\                     
 2(x+y)(1-x+y)	    & (x+y)(-x+y-1)	  & x+y    \\                    
 2(-x^2+xy-y^2+x-y) & 2(-x^2+xy-y^2-x+y)   & 2(x-y)                     
    \end{matrix}\right)
          \\[3ex]
    &=& 2(x+y)^2\det\left(
    \begin{matrix}
 x-y-1  	    & 2(x-y+1)	  & -1   \\                     
 2(1-x+y)	    & -x+y-1	  & 1    \\                    
 -x^2+xy-y^2+x-y & -x^2+xy-y^2-x+y & x-y                     
    \end{matrix}\right)
        \\[3ex]
    &=& 2(x+y)^2(x-y)(1-x^2+4xy-y^2) .
  \end{array}
\]
As $y\notin\{x,-x\}$ and $\Char\FF\ne2$, this amounts to the condition %
\(%
x^2 - 4xy + y^2 = 1 %
\). %

With $x=u+v$ and $y=u-v$ the condition above becomes %
\(%
-2u^2+6v^2 = 1 
\). %
Using that relation, we obtain coordinates (written as
columns, to save some space) for the points as follows:
\[
  \arraycolsep=4pt%
  \begin{array}{|*{15}{c|}}
    \hline
p_{13} & 
p_{23} & 
p_{03} & 
p_{14} & p_{15} & 
p_{24} & p_{25} & 
p_{04} & p_{05} & 
p_{01} & p_{02} & p_{12} & p_{34} & p_{35} & p_{45}
\\\hline
1 & 2 & 1 & 1 & -1 & 0 & 0 & 1 & -1 & 1+2v & 1-4v & 1+v & u+v  & u-v  & 1-2v
\\                                                 
2 & 1 & 1 & 0 & 0 & 1 & -1 & 1 & -1 & 1+4v & 1-2v & 1-v & u-v  & u+v  & 1+2v
\\
 0 & 0 & 0 & 1 & 1 & 1 & 1 & 1 &  1 & -2u  & -2u  &  u  &  1   &  1   & -2u
    \\\hline
  \end{array}
\]
In this description, it is obvious that $p_{13}=p_{23}$ if
$\Char\FF=3$. This is why we have excluded $\Char\FF=3$ right away
from the start.

We also give coordinates for the lines (the column for $p_{ij}+p_{km}$
is labeled $ij*km$):
\[
  \arraycolsep=4pt%
  \begin{array}{|*{9}{c|}}
    \hline
03*14&03*15&04*13&05*13&04*15&05*14&03*12& 04*12 & 05*12 \\\hline
 -1  &  1  & -2  &  2  &  1  & -1  & -u  & 1-u-v & v-u-1 \\
  1  & -1  &  1  & -1  & -2  &  2  &  u  & u-v-1 & u+v+1 \\
  1  &  1  &  1  &  1  &  1  &  1  & 2v  &  2v   &  2v   \\\hline
  \end{array}
\]
\[
  \begin{array}{|*{9}{c|}}
    \hline
 01*24 & 01*25 & 02*14 & 02*15 &01*23 & 02*13 \\\hline
 u+v-1 & u-v+1 & u+v   & v-u   & -2u  & -4u   \\ 
 -u+v  & -u-v  & 1-u+v & u+v+1 & 4u   & 2u    \\
 u-v   & -u-v  & -u-v  & v-u   & 6v+1 & 6v-1     \\\hline
  \end{array}
\]
Depending on the characteristic of~$\FF$, one has to avoid some
special choices of the parameters $u,v$ (and thus for $x,y$) where
certain of these points or lines coincide (see the list
items~\ref{firstCondition} to~\ref{lastCondition} below). This leads
to a finite set of quadratic conditions. If the field~$\FF$ is large
enough, however, feasible choices of the parameters will remain. In
those cases, we obtain dominant embeddings of~$\WW$.

\subsection*{Some coincidences}

\begin{ndef}\label{firstCondition}
  $u,v \notin\{\frac12,-\frac12\}$:
  
  $v^2=\frac14 \iff 2u^2 = \frac32-1 \iff u^2=\frac14$ and
  $u^2=\frac14=v^2 \implies 0 \in \{x,y\}$.
\end{ndef}

\begin{ndef}
  If $\Char\FF=3$ then $p_{13}=p_{23}$, and $\Line{05}{13} =
  \Line{05}{14}$. 
\end{ndef}

\begin{ndef}
  $u^2=-2 \land v^2=-\frac12 \implies
  \Line{03}{12}\in\{\Line{03}{14},\Line{03}{15}\}$
\end{ndef}

\begin{ndef}
  $(u-\frac12)^2 = 15 = (v-\frac32)^2 \implies
  \Line{01}{24}=\Line{05}{13}$
\end{ndef}

\begin{ndef}
  $u=-\frac52\land v=-\frac32 \implies \Line{01}{25}=\Line{05}{12}$
\end{ndef}

\begin{ndef}
  $u=\frac52\land v=\frac32 \implies \Line{02}{14}=\Line{04}{12}$
\end{ndef}

\begin{ndef}
  $\bigl((u+\frac32)^2=-1\bigr) \land \bigl(v=-u-1\bigr) \implies
  \Line{02}{14}=\Line{05}{12}$
\end{ndef}

\begin{ndef}
  $u=\frac52\land v=\frac32 \implies \Line{02}{15}=\Line{04}{15}$
\end{ndef}

\begin{ndef}
  $\Char\FF=47 \land u=-\frac27 \land v =\frac17 \implies
  \Line{02}{15}=\Line{03}{12}$ 
\end{ndef}

\begin{ndef}
  $u=-\frac52 \land v=\frac32 \implies \Line{02}{15}=\Line{05}{12}$
\end{ndef}

\begin{ndef}
  $(v+\frac14)^2=-\frac94 \land u=-3v-\frac12 \implies
  \Line{01}{23}=\Line{04}{15}$ 
\end{ndef}

\begin{ndef}
  $(v-\frac14)^2=-\frac94 \land u=3v-\frac12 \implies
  \Line{01}{23}=\Line{05}{14}$ 
\end{ndef}

\begin{ndef}
  $u=\frac52\land v=-\frac32 \implies \Line{01}{23}=\Line{04}{12}$
\end{ndef}

\begin{ndef}
  $u=-\frac52\land v=-\frac32 \implies \Line{01}{23}=\Line{05}{12}$
\end{ndef}

\begin{ndef}
  $(v-\frac12)^2=-\frac12 \land u=3v-1 \implies
  \Line{01}{23}=\Line{01}{24}$ 
\end{ndef}

\begin{ndef}
  $u=\frac52\land v=\frac32 \implies \Line{01}{23}=\Line{01}{15}$
\end{ndef}

\begin{ndef}
  $\Char\FF=29 \land u=\frac7{19} \land v=-\frac5{16} \implies
  \Line{01}{23}=\Line{02}{14}$ 
\end{ndef}

\begin{ndef}
  $(v-\frac14)^2=-\frac1{16} \land u=3v-\frac12 \implies
  \Line{02}{13}=\Line{04}{13}$ 
\end{ndef}

\begin{ndef}
  $(v-\frac14)^2=-\frac1{16} \land u=-3v+\frac12 \implies
  \Line{02}{13}=\Line{05}{13}$ 
\end{ndef}

\begin{ndef}
  $u=\frac14=v \implies \Line{02}{13}=\Line{01}{25}$
\end{ndef}

\begin{ndef}
  $u=-\frac52 \land v=-\frac32 \implies \Line{02}{13}=\Line{02}{14}$ 
\end{ndef}

\begin{ndef}\label{lastCondition}
  $u=-\frac32 \land v=-\frac16 \implies \Line{02}{13}=\Line{02}{15}$
\end{ndef}



\vfil\noindent
Norbert Knarr, Markus J. Stroppel\\[1ex]
LExMath \\
Fak. Mathematik und Physik \\
Universität Stuttgart \\
70550 Stuttgart \\
Germany

\end{document}